\documentclass[smallextended]{svjour3}

\usepackage{graphicx}
\usepackage{amscd,amsfonts,amssymb,amsmath,latexsym,array,booktabs}
\usepackage{enumitem}
\usepackage{times}
\providecommand{\diff}{\mathop{}\!\mathrm{d}}
\newcommand\cA{{\cal A}}
\newcommand\cC{{\cal C}}
\newcommand\cD{{\cal D}}
\newcommand\cE{{\cal E}}
\newcommand\cG{{\cal G}}
\newcommand\cL{{\cal L}}
\newcommand\cR{{\cal R}}
\newcommand\cS{{\cal S}}
\newcommand\cPD{{\cal P}_{\!D}}

\newcommand{\bbn}{\mathbb{N}}
\newcommand{\bbp}{\mathbb{P}}
\newcommand{\bbe}{\mathbb{E}}
\newcommand{\eps}{\varepsilon}
\newcommand{\Ind}{\mathbf{1}}

\newtheorem{assumption}{Assumption}

\begin{document}

\title{Ruin with premium flow in a non-homogeneous Sparre Andersen model
with investments: two dominance regimes}

\titlerunning{Ruin in a non-homogeneous Sparre Andersen model}

\author{Platon Promyslov}

\authorrunning{P. Promyslov}

\institute{Platon Promyslov \at
  HSE University, Faculty of Computer Science, Moscow, Russia\\
  \email{platon.promyslov@gmail.com}}

\date{Received: date / Accepted: date}

\maketitle

\begin{abstract}
We study ruin in a Sparre Andersen model with investments, allowing independent increments of the return process that need not be stationary and independent interclaim times that need not be identically distributed. In the insurance-dominated regime, for dominated-variation claims with positive decrease, we prove tail asymptotic independence of discounted claims and the full asymptotic equivalence of the ruin probability, the aggregate discounted-claim tail, and its explicit single-jump representation. The matching upper bound for aggregate discounted claims is established within the model. The argument accommodates every nondecreasing premium flow with finite total discounted value, without premium moments or negative moments of discount factors. For regularly varying claims, the asymptotic constant is obtained by Potter bounds and dominated convergence. The averaged contraction condition includes Poisson arrivals. In the financial regime we identify the Cram\'er exponent, the exact asymptotics for one heavy factor with the smallest tail index, and the convolution-equivalent subcritical and critical renewal regimes. Numerical experiments illustrate the insurance asymptotics, finite-product formulas, the Goldie constant, and a deterministic Hill-estimator benchmark.
\keywords{Sparre Andersen model \and Ruin probability \and Heavy tails
\and Non-homogeneous environment \and Investments \and Premium flow
\and Kesten--Goldie theory \and Dominated variation \and Rare event
simulation}
\subclass{60G51 \and 60G70 \and 91G05 \and 65C05}
\end{abstract}

\section{Introduction}
\label{sec:intro}

The capital of an insurer with investments is driven by premium income, claim payments, and the return on the investment portfolio. A classical theme is the transition from exponential to power-like ruin asymptotics in the presence of risky investments; see Paulsen
\cite{Paulsen1993,PaulsenGjessing1997}, Frolova, Kabanov and
Pergamenshchikov \cite{FKP2002}, and Kalashnikov and Norberg
\cite{KN2002}. For renewal and Sparre Andersen models, closely related
results were obtained in \cite{EKS,KLP2026,Promyslov2026}; the related L\'evy-driven generalized Ornstein--Uhlenbeck problem is treated in
\cite{KP2020}. These works concern homogeneous, usually L\'evy--renewal,
environments.

The first object of the present paper is the discounted aggregate claim process and the ultimate ruin probability in a less homogeneous setting. The log-return process $\xi$ has independent, not necessarily stationary, increments (PII), and the interclaim times are independent but need not be identically distributed. Thus the factors
\begin{equation*}
\mathbf D(\infty)=\sum_{i=1}^{\infty}X_i\Pi_i,\qquad
\Pi_i=e^{-\xi(\tau_i)}=\prod_{j=1}^{i}W_j,\qquad
W_j=e^{\xi(\tau_{j-1})-\xi(\tau_j)},
\end{equation*}
may be dependent even when the claims are conditionally independent given the whole environment. The analysis therefore retains the dependence between claim sizes and their discount factors.

\subsection{Published background and position of the results}

On the heavy-claim side, discounted sums and randomly weighted sums were studied by Tang and Tsitsiashvili \cite{TT2003,TTWeighted2003}; uniform estimates for aggregate claims were developed by Hao and Tang
\cite{HaoTang2008}. Foss and Richards \cite{FossRichards2010} analysed
conditional independence in single-big-jump asymptotics. More recent published work includes uniform estimates for multidimensional renewal models with c\`adl\`ag returns \cite{KPX2024}, and estimates uniform over all horizons for multidimensional renewal models with multivariate subexponential claims under a constant interest force \cite{KLP2026u}. Hult and Lindskog \cite{HultLindskog2011} studied finite-time ruin under general semimartingale investments and heavy-tailed claims. For infinite randomly weighted sums, tail equivalences of this type are known in the intermediate- and consistently-varying classes when the weights are independent of the claims \cite{ZhangShenWeng,OlveraCravioto}.

These references address important aspects of insurance risk, but none provides the ultimate-ruin result for the class $\cD\cap\cL$ with $J_F^->0$ or with claims retaining their dependence on the environment through the premium flow considered here.

The financially dominated part uses the stochastic fixed-point theory for $R\overset{d}{=}AR+B$. The Cram\'er case with a margin is the Kesten--Goldie theorem \cite{Kesten1973,Goldie1991,BDM}. Two genuinely different boundary mechanisms are relevant below. A critical additive term leads to integrated slowly varying corrections
\cite{DamekKolodziejek2020}. A heavy multiplicative factor with
$\bbe[A^\beta]<1$ requires convolution equivalence and leads to the Damek--Dyszewski asymptotics \cite{DamekDyszewski2018}, while the critical renewal case with infinite tilted mean is covered by Kevei's strong renewal approach \cite{Kevei2016}.

Our contributions are as follows. First, under a uniform tail model and an averaged contraction condition, we prove tail asymptotic independence and the unconditional equivalence $\psi(u)\sim\bbp(\mathbf D(\infty)>u)\sim\Sigma(u)\sim\widetilde\Sigma(u)$. The aggregate upper bound is proved in Proposition~\ref{prop:aggregate_upper}. Although the theorem is stated for $F\in\cD\cap\cL$, contraction presupposes $J_F^->0$; hence the actual class is $\cD\cap\cA$. Corollary~\ref{cor:RV} specializes the result to regularly varying claims and evaluates the asymptotic constant by dominated convergence.

Second, the premium argument uses a nondecreasing flow with $\hat C(\infty)<\infty$ a.s., with conditional claim independence retained after the premium flow is included in the environment. The averaged contraction condition is imposed separately for the two exponents; it yields $\bbe[\Pi_n^q]\le\rho^n$ by induction and Lyapunov's inequality and covers Poisson arrivals.

Third, for i.i.d.\ pure-power discount factors, contraction automatically creates a Cram\'er root $\kappa$ below the tail index $\beta$. Consequently, the perpetuity tail is governed by $x^{-\kappa}$, while polylogarithmic corrections at $\beta$ occur only for finite products. We also give the convolution-equivalent subcritical asymptotics, the full Kevei critical asymptotics with its constant, and a one-heavy-factor theorem in which the heavy factor is the unique factor with the smallest tail index. No assertion is made for several heavy factors sharing that index.

\subsection{A multiasset interpretation and an explicit PII example}
\label{subsec:multiasset}

The word ``multiasset'' refers to the construction of $\xi$, not to a multivariate claim model. Let $S^0(t)=e^{rt}$ be a bank account and let $S^1,\dots,S^d$ satisfy, with deterministic bounded coefficients,
\begin{equation*}
\frac{\diff S^j(t)}{S^j(t-)}=\mu_j(t)\diff t
+\sum_{k=1}^{d}\sigma_{jk}(t)\diff B_k(t),\qquad j=1,\dots,d,
\end{equation*}
where $B_1,\dots,B_d$ are independent Brownian motions. Continuous rebalancing with deterministic portfolio fractions $\pi_0(t)=1-\sum_{j\ge1}\pi_j(t)$ and $\pi_1(t),\dots,\pi_d(t)$ gives the log-return of the portfolio value:
\begin{equation*}
\xi(t)=\int_0^t\Bigl(r+\sum_{j=1}^d\pi_j(s)(\mu_j(s)-r)
-\tfrac12\pi(s)^{\!T}\mathcal V(s)\pi(s)\Bigr)\diff s
+\int_0^t\pi(s)^{\!T}\sigma(s)\diff B(s),
\end{equation*}
where $\mathcal V=\sigma\sigma^T$. This process has independent increments and is non-stationary whenever the coefficients or fractions genuinely change with time. For example, with one risky asset and the bank account, $\pi_1(t)=\pi_{\mathrm b}+(\pi_{\mathrm a}-\pi_{\mathrm b})e^{-t}$ produces a two-asset, non-stationary PII return. Constant $\pi_1$ instead gives the familiar one-dimensional geometric Brownian motion model. For deterministic claim times, $\log\Pi_i$ is normal with cumulative, generally unequal, means and variances; hence the quadrature formula
\eqref{eq:closed_form} has an immediate cumulative-moment analogue. For
random claim times, the corresponding unconditional law is a mixture of such normal laws. The numerical example in Section~\ref{sec:numerics} is a homogeneous scalar one.

\subsection{The premium-flow difficulty and the method}
\label{subsec:difficulty}

Premiums and claims depend through the same return process, so a standard independent light-plus-heavy convolution theorem is unavailable. A tempting decomposition into past and future discounted premiums requires division by $\Pi_k$ and hence negative moments; moreover, after a random claim time the future increments need not be unconditionally independent of the past.

We work conditionally on the environment $\cE$, which includes the claim times, the return path, and the premium flow. Given $\cE$, the whole $\hat C(\infty)$ is measurable and appears only as an additive threshold in $\{X_k\Pi_k>u+\hat C(\infty)\}$. No division by $\Pi_k$ occurs. This yields the lower bound without any premium moment. Moment conditions appear only in Lemma~\ref{lem:premium}, which supplies a convenient sufficient condition for $\hat C(\infty)<\infty$ a.s.

Section~\ref{sec:model} introduces the model. Section~\ref{sec:insurance} proves the insurance-dominated results. Section~\ref{sec:financial} treats pure-power financial factors, and Section~\ref{sec:critical} treats the subcritical and critical recurrences. Sections~\ref{sec:numerics} and
\ref{sec:second_order} contain the numerical work and a second-order
heuristic for the lower endpoint of the ruin sandwich, not a second-order theorem for $\psi$.

\section{Notation, distribution classes and the model}
\label{sec:model}

\subsection{Distribution classes}

All distributions are concentrated on $[0,\infty)$; $\bar F(x)=1-F(x)$ and we assume $\bar F(x)>0$ for all $x$. We recall the standard definitions (see \cite{FKZ2013,BGT1987}).

\begin{definition}
\label{def:classes}
\begin{enumerate}[label=\textup{(\alph*)},leftmargin=2.2em]
\item $F\in\cL$ (\emph{long-tailed}) if $\bar F(x-y)\sim\bar F(x)$ as
$x\to\infty$ for every fixed $y$.
\item $F\in\cS$ (\emph{subexponential}) if
$\overline{F^{*2}}(x)\sim2\bar F(x)$.
\item $F\in\cD$ (\emph{dominated variation}) if
$\limsup_{x\to\infty}\bar F(vx)/\bar F(x)<\infty$ for some (equivalently, every) $v\in(0,1)$.
\item $F\in\cPD$ (\emph{positive decrease}) if
$\limsup_{x\to\infty}\bar F(vx)/\bar F(x)<1$ for some $v>1$
  \cite[\S2.1]{BGT1987}; further $\cA:=\cS\cap\cPD$.
\item $F\in\cR_{-\beta}$ (\emph{regular variation}) if
$\bar F(vx)/\bar F(x)\to v^{-\beta}$ for all $v>0$.
\end{enumerate}
The \emph{Matuszewska indices} are defined through $\bar F^{*}(v)=\limsup_{x}\bar F(vx)/\bar F(x)$ and $\bar F_{*}(v)=\liminf_{x}\bar F(vx)/\bar F(x)$:
\begin{equation*}
J_F^{+}=-\lim_{v\to\infty}\frac{\log\bar F_{*}(v)}{\log v},\qquad
J_F^{-}=-\lim_{v\to\infty}\frac{\log\bar F^{*}(v)}{\log v},\qquad
0\le J_F^-\le J_F^+ .
\end{equation*}
\end{definition}

One has $\cR_{-\beta}\subset\cC\subset\cD\cap\cL\subset\cS\subset\cL$, where $\cC$ is the class of consistently varying distributions, $\lim_{v\downarrow1}\limsup_{x\to\infty}\bar F(vx)/\bar F(x)=1$; moreover $\cD\cap\cL=\cD\cap\cS$ and $\cD\cap\cA=\cD\cap\cPD\cap\cS$. It is known that $F\in\cD\iff J_F^+<\infty$ and $F\in\cPD\iff J_F^->0$
\cite[\S2.1.2]{BGT1987}; in particular $F\in\cD\cap\cA$ implies
$0<J_F^-\le J_F^+<\infty$. Further, for any $q>J_F^+$ one has $x^{-q}=o(\bar F(x))$; finally, for $F\in\cD$ and any $0<q_1<J_F^-\le J_F^+<q_2$ there are $C_\ast\ge1$ and $x_1$ such that
\begin{equation}
\label{eq:potter}
C_\ast^{-1}\min\bigl\{v^{-q_1},v^{-q_2}\bigr\}
\le\frac{\bar F(vx)}{\bar F(x)}
\le C_\ast\max\bigl\{v^{-q_1},v^{-q_2}\bigr\},
\qquad x\ge x_1,\ vx\ge x_1 .
\end{equation}
The bound \eqref{eq:potter} is the two-sided analogue of the Potter inequalities for the class $\cD$; see
\cite[Prop.~2.2.1]{BGT1987}. It motivates the presence of \emph{two}
exponents $p_1<J_F^-\le J_F^+<p_2$ in Assumption~\ref{ass:contraction}.

\subsection{The model}

\begin{itemize}[leftmargin=1.6em]
\item $\{\theta_i\}_{i\ge1}$: interclaim times, $\tau_0=0$,
$\tau_i=\theta_1+\dots+\theta_i$, $N(t)=\sup\{i\ge0:\tau_i\le t\}$;
\item $\{\xi(t)\}_{t\ge0}$: the log-return process,
$e^{-\xi(t)}$ the discount factor;
\item $W_i=e^{\xi(\tau_{i-1})-\xi(\tau_i)}$,
$\Pi_i=e^{-\xi(\tau_i)}=\prod_{j\le i}W_j$, $\Pi_0=1$;
\item $X_i\ge0$: claim sizes,
$\mathbf D(\infty)=\sum_{i\ge1}X_i\Pi_i$;
\item $\hat C(t)$: a nondecreasing premium functional with
$\hat C(0)=0$. In the intensity representation used for sufficient conditions and numerical examples, $\hat C(t)=\int_0^te^{-\xi(s)}c(s)\diff s$ and $\zeta_j=\int_{\tau_{j-1}}^{\tau_j}e^{-\xi(s)}c(s)\diff s$;
\item capital $U(t)=u+\hat C(t)-\sum_{i=1}^{N(t)}X_i\Pi_i$, $u>0$, and
$\psi(u)=\bbp(\inf_{t\ge0}U(t)<0)$.
\end{itemize}

The environment is
\begin{equation}
\label{eq:sigma_algebras}
\cG:=\sigma(\theta_i,\ i\ge1),\qquad
\cE:=\cG\vee\sigma(\xi(t),\ t\ge0)
       \vee\sigma(\hat C(t),\ t\ge0).
\end{equation}
Thus $\Pi_i$, $\zeta_j$, and $\hat C(t)$ are $\cE$-measurable. Including the premium flow in $\cE$ is part of the model: conditional claim independence and \eqref{eq:h_condition} must hold after this enlargement, so premiums carry no information about claim sizes beyond that already present in the environment. The general theorem assumes $\hat C(\infty)<\infty$ a.s.; no special intensity $c$ is needed there.

\subsection{Assumptions}

\begin{assumption}[Environment]
\label{ass:env}
The variables $\{\theta_i\}_{i\ge1}$ are independent, positive, and $\tau_i\to\infty$ a.s. The process $\{\xi(t)\}$ is c\`adl\`ag, has independent increments, $\xi(0)=0$, and is independent of $\{\theta_i\}$.
\end{assumption}

\begin{assumption}[Conditional claim model]
\label{ass:claims}
The claim sizes $X_i\ge0$ are conditionally independent given $\cE$. There exist a distribution function $F$ with $\bar F(x)>0$ for all $x$ and Borel functions $h_i\ge0$ with $\bar h:=\sup_i\|h_i\|_\infty<\infty$ such that, for a regular version of the conditional tails and simultaneously for all $x>0$,
\begin{equation}
\label{eq:h_condition}
\bbp(X_i>x\mid\cE)=h_i(W_i)\bar F(x)(1+\eps_i(x,W_i)),
\end{equation}
where
\begin{equation*}
\bar\eps(z):=\sup_{i\ge1}\operatorname*{ess\,sup}_{w}
\sup_{x\ge z}|\eps_i(x,w)|\xrightarrow[z\to\infty]{}0 .
\end{equation*}
The essential supremum in $w$ is taken with respect to the law of $W_i$. We assume $\bbe[h_i(W_i)]=1$ (hence $\bar h\ge1$).
\end{assumption}

\begin{assumption}[Contraction on average]
\label{ass:contraction}
Put $m_q(a,b):=\bbe[e^{-q(\xi(b)-\xi(a))}]$, $0\le a\le b$. There exist $0<p_1<J_F^-\le J_F^+<p_2$ and $\rho\in(0,1)$ such that
\begin{equation}
\label{eq:contraction}
\sup_{i\ge1}\ \sup_{a\ge0}
\bbe\bigl[m_{p_j}(a,a+\theta_i)\bigr]\le\rho,
\qquad j=1,2 .
\end{equation}
\end{assumption}

\begin{remark}[Scope of the claim-tail class]
Assumption~\ref{ass:contraction} presupposes $J_F^->0$, i.e.\ $F\in\cPD$. Thus, under this assumption, $F\in\cD\cap\cL$ is equivalent to $F\in\cD\cap\cL$ with $J_F^->0$, and hence to $F\in\cD\cap\cA$.
\end{remark}

\begin{remark}[Why the averaged condition matters]
\label{rem:contraction_form}
For fixed $q$, set $\varphi_{i,q}(a):=\bbe[m_q(a,a+\theta_i)]$. Since $\theta_i$ is independent of the preceding interclaim times, \eqref{eq:contraction} is exactly the uniform bound needed in the induction of Lemma~\ref{lem:moments}. It does not require $\operatorname*{ess\,inf}_i\theta_i>0$.

If $\xi$ is a L\'evy process and $m_q(a,b)=e^{(b-a)\phi(q)}$, then Poisson arrivals of rate $\lambda$ give
\begin{equation*}
\bbe[m_q(a,a+\theta_i)]
=\int_0^\infty e^{t\phi(q)}\lambda e^{-\lambda t}\diff t
=\frac{\lambda}{\lambda-\phi(q)}<1
\end{equation*}
whenever $\phi(q)<0$. Thus the classical Poisson stream is covered. The numerical example in Section~\ref{subsec:num_insurance} uses deterministic interclaim times.
\end{remark}

\begin{assumption}[Sufficient moment condition for premiums]
\label{ass:premium}
For the intensity representation, $c$ is deterministic Borel and $0\le c(s)\le c_1<\infty$. Moreover, $p_2\ge1$, $\sup_i\bbe[\theta_i^{p_2-1}]<\infty$, and there are $\gamma>0$ and $C_P<\infty$ such that for all $a\ge0$ and $s\ge0$,
\begin{equation}
\label{eq:premium_cond}
m_{p_2}(a,a+s)\le C_Pe^{-\gamma s}.
\end{equation}
This assumption is used only in Lemma~\ref{lem:premium}, not in the main ruin theorem.
\end{assumption}

\section{Insurance dominance: ruin with premium flow}
\label{sec:insurance}

Throughout this section
\begin{equation*}
\Sigma(x):=\sum_{i\ge1}\bbp(X_i\Pi_i>x),\qquad
\widetilde\Sigma(x):=\sum_{i\ge1}
\bbe\bigl[h_i(W_i)\bar F(x/\Pi_i)\bigr].
\end{equation*}

\subsection{Moment and tail estimates}

\begin{lemma}[Contraction of product moments]
\label{lem:moments}
Under Assumptions~\ref{ass:env} and~\ref{ass:contraction}, for every $q\in[p_1,p_2]$ and every $n\ge0$,
\begin{equation*}
\bbe[\Pi_n^q]\le\rho^n .
\end{equation*}
\end{lemma}

\begin{proof}
First let $q=p_j$, $j=1,2$. Given $\cG$ the claim times are deterministic and the increments of $\xi$ over disjoint intervals remain independent, so
\begin{equation*}
\bbe[\Pi_n^q\mid\cG]=\prod_{i=1}^n m_q(\tau_{i-1},\tau_i).
\end{equation*}
Write $\varphi_{i,q}(a)=\bbe[m_q(a,a+\theta_i)]$. Independence of $\theta_n$ from $\theta_1,\dots,\theta_{n-1}$ gives
\begin{equation*}
\bbe[\Pi_n^q]
=\bbe\Bigl[\Pi_{n-1}^q\varphi_{n,q}(\tau_{n-1})\Bigr]
\le\rho\,\bbe[\Pi_{n-1}^q],
\end{equation*}
and induction proves the endpoint bounds. For $p_1<q<p_2$, Lyapunov's inequality yields
\begin{equation*}
\bbe[\Pi_n^q]\le
\bigl(\bbe[\Pi_n^{p_1}]\bigr)^{(p_2-q)/(p_2-p_1)}
\bigl(\bbe[\Pi_n^{p_2}]\bigr)^{(q-p_1)/(p_2-p_1)}
\le\rho^n .
\end{equation*}
\smartqed\qed
\end{proof}

\begin{lemma}[Uniform term bound and summability]
\label{lem:uniform}
Let Assumptions~\ref{ass:env}--\ref{ass:contraction} hold and $F\in\cD$. Then there are $C<\infty$, $c_*>0$, and $x_0$ such that for all $x\ge x_0$,
\begin{equation}
\label{eq:uniform_bound}
\bbp(X_i\Pi_i>x)\le C\rho^i\bar F(x),\qquad
c_*\bar F(x)\le\Sigma(x)\le\frac{C\rho}{1-\rho}\bar F(x).
\end{equation}
Consequently,
\begin{equation}
\label{eq:tail_summability}
\sup_{x\ge x_0}\frac{\sum_{i>K}\bbp(X_i\Pi_i>x)}{\Sigma(x)}
\le\frac{C\rho^{K+1}}{(1-\rho)c_*}
\xrightarrow[K\to\infty]{}0 .
\end{equation}
The same upper geometric bound, with a possibly different $C$, holds for the summands of $\widetilde\Sigma$.
\end{lemma}

\begin{proof}
Choose $x_1$ larger than the Potter threshold in \eqref{eq:potter} and such that $\bar\eps(x_1)\le1/2$. On $\{\Pi_i\le x/x_1\}$,
\eqref{eq:h_condition} and the right Potter inequality give
\begin{equation*}
\bbp(X_i\Pi_i>x\mid\cE)
\le\frac32\bar h C_*
(\Pi_i^{p_1}+\Pi_i^{p_2})\bar F(x).
\end{equation*}
On the complementary event, the probability is at most $\bbp(\Pi_i>x/x_1)$. Averaging and applying Lemma~\ref{lem:moments} and Markov's inequality yield the first bound, since $x^{-p_2}=o(\bar F(x))$ for $p_2>J_F^+$. Summation gives the upper bound for $\Sigma$, and the identical computation with $1+\eps_i$ replaced by $1$ gives the statement for $\widetilde\Sigma$.

For the lower bound, on $\{\Pi_1\le x/x_1\}$,
\begin{equation*}
\bbp(X_1\Pi_1>x)\ge\frac12C_*^{-1}\bar F(x)\,
\bbe[h_1(W_1)\min\{\Pi_1^{p_1},\Pi_1^{p_2}\}
\Ind_{\{\Pi_1\le x/x_1\}}].
\end{equation*}
By monotone convergence the expectation has a positive limit: $\Pi_1>0$ a.s.\ and $\bbe[h_1(W_1)]=1$, so $h_1(W_1)$ is positive with positive probability. This supplies $c_*>0$.
\smartqed\qed
\end{proof}

\begin{lemma}[Tail asymptotic independence]
\label{lem:H1}
Under Assumptions~\ref{ass:env}--\ref{ass:contraction} and $F\in\cD$, for every $i\ne j$,
\begin{equation}
\label{eq:diagonal_TAI}
\bbp(X_i\Pi_i>x,\ X_j\Pi_j>x)=o(\bar F(x)),\qquad x\to\infty .
\end{equation}
More generally, as $\min\{x,y\}\to\infty$,
\begin{equation}
\label{eq:two_level_TAI}
\bbp(X_i\Pi_i>x,\ X_j\Pi_j>y)
=o\bigl(\bar F(x)+\bar F(y)\bigr).
\end{equation}
\end{lemma}

\begin{proof}
With $x_1$ as above, put $Y_k:=\frac32\bar h C_*(\Pi_k^{p_1}+\Pi_k^{p_2})$. Conditional independence given $\cE$ implies, for $i\ne j$,
\begin{multline*}
\bbp(X_i\Pi_i>x,\ X_j\Pi_j>x)
\le \bar F(x)\,\bbe\bigl[Y_i\min\{1,Y_j\bar F(x)\}\bigr]\\
+\bbp(\Pi_i>x/x_1)+\bbp(\Pi_j>x/x_1).
\end{multline*}
For fixed $i,j$, $\bbe Y_i<\infty$, and the integrand tends to zero a.s.\ and is dominated by $Y_i$. Hence the expectation is $o(1)$. The other two terms are $O(x^{-p_2})=o(\bar F(x))$ by Markov's inequality, proving
\eqref{eq:diagonal_TAI}.

For \eqref{eq:two_level_TAI}, put $z:=\min\{x,y\}$. Both exceedances imply $X_i\Pi_i>z$ and $X_j\Pi_j>z$. Since $\bar F(x)+\bar F(y)\ge\bar F(z)$, applying \eqref{eq:diagonal_TAI} at the level $z$ proves the claim.
\smartqed\qed
\end{proof}

\begin{lemma}[Tail representation]
\label{lem:tail_representation}
Under the hypotheses of Lemma~\ref{lem:uniform}, $\Sigma(x)\sim\widetilde\Sigma(x)$ as $x\to\infty$.
\end{lemma}

\begin{proof}
For $R\ge x_1$ with $\bar\eps(R)\le1/2$, split the difference
\begin{equation*}
\bbp(X_i\Pi_i>x)-\bbe[h_i(W_i)\bar F(x/\Pi_i)]
=\bbe[h_i(W_i)\bar F(x/\Pi_i)\eps_i(x/\Pi_i,W_i)]
\end{equation*}
at $\Pi_i=x/R$. On $\{\Pi_i\le x/R\}$, its absolute value is bounded by $\bar\eps(R)$ times a geometrically summable Potter bound. On the complement, the two subtracted quantities contribute at most $2\bar h\,\bbp(\Pi_i>x/R)\le2\bar h R^{p_2}x^{-p_2}\rho^i$. Consequently, for constants independent of $x$ and $R$,
\begin{equation*}
|\Sigma(x)-\widetilde\Sigma(x)|
\le C\bar\eps(R)\bar F(x)+CR^{p_2}x^{-p_2}.
\end{equation*}
Divide by $\Sigma(x)\ge c_*\bar F(x)$, let $x\to\infty$, and then $R\to\infty$.
\smartqed\qed
\end{proof}

\begin{proposition}[Upper bound for aggregate discounted claims]
\label{prop:aggregate_upper}
Let Assumptions~\ref{ass:env}--\ref{ass:contraction} hold and $F\in\cD\cap\cL$. Then
\begin{equation*}
\limsup_{x\to\infty}\frac{\bbp(\mathbf D(\infty)>x)}{\Sigma(x)}\le1 .
\end{equation*}
\end{proposition}

\begin{proof}
Write $Z_i:=X_i\Pi_i$, $D_K:=\sum_{i\le K}Z_i$, $T_K:=\sum_{i>K}Z_i$, $C_1:=\tfrac32\bar hC_*$ and $Y_i:=\Pi_i^{p_1}+\Pi_i^{p_2}$, so that $\bbe Y_i\le2\rho^i$ by Lemma~\ref{lem:moments}; $x_1$ and $C_*$ are as in the proof of Lemma~\ref{lem:uniform}. By a monotone-class argument, conditional independence of $X_1,X_2,\dots$ given $\cE$ implies that $\sigma(X_i,\,i\in I)$ and $\sigma(X_i,\,i\notin I)$ are conditionally independent given $\cE$ for every $I\subset\bbn$.

\emph{Step 0 (a conditional bound).} For all $i\ge1$, $c\in(0,1]$ and
$x\ge x_1$,
\begin{equation}
\label{eq:cond_bound}
\bbp(Z_i>cx\mid\cE)\le C_1c^{-p_2}\,Y_i\,\bar F(x)
+\Ind_{\{\Pi_i>cx/x_1\}} .
\end{equation}
Indeed, on $\{\Pi_i\le cx/x_1\}$ put $v:=c/\Pi_i$; then $vx\ge x_1$, and
\eqref{eq:h_condition}, \eqref{eq:potter} give
$\bbp(X_i>vx\mid\cE)\le\tfrac32\bar h\,\bar F(vx)
\le C_1\max\{v^{-p_1},v^{-p_2}\}\bar F(x)\le C_1c^{-p_2}Y_i\bar F(x)$,
because $c\le1$ and $p_1<p_2$.

\emph{Step 1 (the remainder of the series).} Fix $r\in(\rho^{1/p_2},1)$ and put
$c_i:=(1-r)r^{i-K-1}$ for $i>K$, so that $\sum_{i>K}c_i=1$. If $Z_i\le\delta c_ix$ for all $i>K$, then $T_K\le\delta x$. Hence, by
\eqref{eq:cond_bound} and Markov's inequality
$\bbp(\Pi_i>y)\le\rho^iy^{-p_2}$, for every $\delta\in(0,1]$ and $x\ge x_1$,
\begin{align*}
\bbp(T_K>\delta x)&\le\sum_{i>K}\bbp(Z_i>\delta c_ix)\\
&\le\sum_{i>K}(\delta c_i)^{-p_2}\rho^i
\bigl[2C_1\bar F(x)+x_1^{p_2}x^{-p_2}\bigr]\\
&=\frac{\rho^{K+1}}{\delta^{p_2}(1-r)^{p_2}(1-\rho r^{-p_2})}
\bigl[2C_1\bar F(x)+x_1^{p_2}x^{-p_2}\bigr].
\end{align*}
Since $x^{-p_2}=o(\bar F(x))$,
\begin{equation}
\label{eq:remainder}
\limsup_{x\to\infty}\frac{\bbp(T_K>\delta x)}{\bar F(x)}
\le C_2\,\delta^{-p_2}\rho^{K+1},\qquad
C_2:=\frac{2C_1}{(1-r)^{p_2}(1-\rho r^{-p_2})}.
\end{equation}
In particular, $T_K<\infty$ a.s.\ for every $K\ge0$.

\emph{Step 2 (shift insensitivity of a single term).} For every $i\ge1$ and
$A>0$,
\begin{equation}
\label{eq:shift}
\bbp(x-A<Z_i\le x)=o(\bar F(x)),\qquad x\to\infty .
\end{equation}
Fix $0<\eta<1/2$ and $M>1$, and let $x\ge2A$ be so large that $x/(2M)\ge x_1$. On $\{\eta\le\Pi_i\le M\}$ put $a:=(x-A)/\Pi_i$; then $a\ge x/(2M)$ and $x/\Pi_i\le a+A/\eta$, so by \eqref{eq:h_condition}
\begin{align*}
\bbp(x-A<Z_i\le x\mid\cE)
&\le\bar h\bigl[\bar F(a)-\bar F(a+A/\eta)+2\bar\eps(a)\bar F(a)\bigr]\\
&\le\bar h\bigl[\delta_{A/\eta}(x/(2M))+2\bar\eps(x/(2M))\bigr]\bar F(a),
\end{align*}
where $\delta_b(y):=\sup_{z\ge y}\bigl(1-\bar F(z+b)/\bar F(z)\bigr)\to0$ as $y\to\infty$ because $F\in\cL$. Moreover, $\bar F(a)\le\bar F(x/(2\Pi_i))\le C_*2^{p_2}Y_i\bar F(x)$. On $\{\Pi_i<\eta\}$ we have $\{Z_i>x-A\}\subset\{X_i>x/(2\Pi_i)\}$ and $1/(2\Pi_i)>1$, hence $\bbp(Z_i>x-A\mid\cE)\le\tfrac32\bar h\,\bar F(x/(2\Pi_i))
\le C_1(2\eta)^{p_1}\bar F(x)$. On $\{\Pi_i>M\}$, \eqref{eq:cond_bound} with
$c=1/2$ gives $\bbp(Z_i>x-A\mid\cE)\le C_12^{p_2}Y_i\bar F(x)+\Ind_{\{\Pi_i>x/(2x_1)\}}$. Taking expectations and using $\bbp(\Pi_i>x/(2x_1))=O(x^{-p_2})=o(\bar F(x))$,
\begin{equation*}
\limsup_{x\to\infty}\frac{\bbp(x-A<Z_i\le x)}{\bar F(x)}
\le C_1(2\eta)^{p_1}+C_12^{p_2}\,\bbe\bigl[Y_i;\ \Pi_i>M\bigr].
\end{equation*}
The left-hand side does not depend on $\eta$ and $M$; letting $\eta\downarrow0$ and $M\to\infty$ proves \eqref{eq:shift}.

\emph{Step 3 (finite sums).} For every fixed $K$,
\begin{equation}
\label{eq:finite_sum}
\limsup_{x\to\infty}
\frac{\bbp(D_K>x)-\sum_{i\le K}\bbp(Z_i>x)}{\bar F(x)}\le0 .
\end{equation}
Let $A>0$. If $D_K>x$ and $Z_i\le x-A$ for all $i\le K$, then the largest term $Z_{i^*}$ satisfies $Z_{i^*}>x/K$ and $D_K-Z_{i^*}>A$. Therefore
\begin{equation*}
\bbp(D_K>x)\le\sum_{i\le K}\bbp(Z_i>x-A)
+\sum_{i\le K}\bbp\bigl(Z_i>x/K,\ D_K-Z_i>A\bigr).
\end{equation*}
Given $\cE$, $Z_i$ and $D_K-Z_i$ are independent, so by
\eqref{eq:cond_bound} with $c=1/K$,
\begin{multline*}
\bbp\bigl(Z_i>x/K,\ D_K-Z_i>A\bigr)\\
\le C_1K^{p_2}\bar F(x)\,\bbe\bigl[Y_i\,\bbp(D_K-Z_i>A\mid\cE)\bigr]
+\bbp\bigl(\Pi_i>x/(Kx_1)\bigr).
\end{multline*}
The last probability is $o(\bar F(x))$. Together with \eqref{eq:shift},
\begin{multline*}
\limsup_{x\to\infty}
\frac{\bbp(D_K>x)-\sum_{i\le K}\bbp(Z_i>x)}{\bar F(x)}\\
\le C_1K^{p_2}\sum_{i\le K}\bbe\bigl[Y_i\,\bbp(D_K-Z_i>A\mid\cE)\bigr].
\end{multline*}
As $A\to\infty$, $\bbp(D_K-Z_i>A\mid\cE)\downarrow0$ a.s.\ (conditional monotone convergence; $D_K-Z_i<\infty$), and the integrand is bounded by $Y_i\in L^1$; hence the right-hand side tends to zero.

\emph{Step 4 (assembly).} Let $h>0$. If $\mathbf D(\infty)>x$ and
$D_K\le x-h$, then $T_K>h$; if, moreover, $T_K\le x/2$, then $D_K>x/2$. Hence
\begin{equation*}
\{\mathbf D(\infty)>x\}\subset\{D_K>x-h\}\cup\{T_K>x/2\}
\cup\{T_K>h,\ D_K>x/2\}.
\end{equation*}
Given $\cE$, $D_K$ and $T_K$ are independent, and $\{D_K>x/2\}\subset\bigcup_{i\le K}\{Z_i>x/(2K)\}$, so
\eqref{eq:cond_bound} with $c=1/(2K)$ yields
\begin{multline*}
\bbp(T_K>h,\ D_K>x/2)\\
\le C_1(2K)^{p_2}\bar F(x)\sum_{i\le K}\bbe\bigl[Y_i\,\bbp(T_K>h\mid\cE)\bigr]
+\sum_{i\le K}\bbp\bigl(\Pi_i>x/(2Kx_1)\bigr).
\end{multline*}
By \eqref{eq:finite_sum} at the level $x-h$, by $\bar F(x-h)\sim\bar F(x)$, and by \eqref{eq:shift} with $A=h$, $\bbp(D_K>x-h)\le\sum_{i\le K}\bbp(Z_i>x)+o(\bar F(x))$. Combining this with
\eqref{eq:remainder} for $\delta=1/2$,
\begin{multline*}
\limsup_{x\to\infty}
\frac{\bbp(\mathbf D(\infty)>x)-\sum_{i\le K}\bbp(Z_i>x)}{\bar F(x)}\\
\le C_22^{p_2}\rho^{K+1}
+C_1(2K)^{p_2}\sum_{i\le K}\bbe\bigl[Y_i\,\bbp(T_K>h\mid\cE)\bigr].
\end{multline*}
Let $h\to\infty$: the last sum vanishes by dominated convergence, because $T_K<\infty$ a.s. Since $\sum_{i\le K}\bbp(Z_i>x)\le\Sigma(x)$ and $\Sigma(x)\ge c_*\bar F(x)$ (Lemma~\ref{lem:uniform}),
\begin{equation*}
\limsup_{x\to\infty}\frac{\bbp(\mathbf D(\infty)>x)}{\Sigma(x)}
\le1+\frac{C_22^{p_2}}{c_*}\,\rho^{K+1},
\end{equation*}
and it remains to let $K\to\infty$ ($C_2$ does not depend on $K$).
\smartqed\qed
\end{proof}

\begin{lemma}[A sufficient light-tail condition for premiums]
\label{lem:premium}
Under Assumptions~\ref{ass:env}, \ref{ass:contraction}, and
\ref{ass:premium}, there is $C_\zeta<\infty$ such that:
\begin{enumerate}[label=\textup{(\roman*)},leftmargin=2.2em]
\item $\bbe[\zeta_j^{p_2}]\le C_\zeta\rho^{j-1}$;
\item $\bbe[\hat C(\infty)^{p_2}]
  \le C_\zeta(1-\rho^{1/p_2})^{-p_2}<\infty$;
\item $\bbp(\hat C(\infty)>x)=o(\bar F(x))$ if $F\in\cD$.
\end{enumerate}
One may take $C_\zeta=c_1^{p_2}C_P\gamma^{-1}\sup_j\bbe[\theta_j^{p_2-1}]$.
\end{lemma}

\begin{proof}
Write $\zeta_j=\Pi_{j-1}\widetilde\zeta_j$, where, on $\{\tau_{j-1}=a\}$,
\begin{equation*}
\widetilde\zeta_j=\int_0^{\theta_j}
e^{-(\xi(a+s)-\xi(a))}c(a+s)\diff s .
\end{equation*}
Given $\tau_{j-1}=a$, the future increments and $\theta_j$ are independent of the past, and hence $\Pi_{j-1}$ and $\widetilde\zeta_j$ are conditionally independent. By Jensen's inequality and
\eqref{eq:premium_cond},
\begin{equation*}
\bbe[\widetilde\zeta_j^{p_2}\mid\tau_{j-1}=a]
\le c_1^{p_2}\,\bbe\Bigl[\theta_j^{p_2-1}
\int_0^{\theta_j}m_{p_2}(a,a+s)\diff s\Bigr]
\le C_\zeta .
\end{equation*}
Since $\bbe[\widetilde\zeta_j^{p_2}\mid\tau_{j-1}]\le C_\zeta$ a.s.,
\begin{equation*}
\bbe[\zeta_j^{p_2}]
=\bbe\Bigl[\bbe[\Pi_{j-1}^{p_2}\mid\tau_{j-1}]\,
\bbe[\widetilde\zeta_j^{p_2}\mid\tau_{j-1}]\Bigr]
\le C_\zeta\,\bbe[\Pi_{j-1}^{p_2}]\le C_\zeta\rho^{j-1}
\end{equation*}
by Lemma~\ref{lem:moments}. This proves (i). Minkowski's inequality gives (ii), and Markov's inequality together with $x^{-p_2}=o(\bar F(x))$ gives (iii).
\smartqed\qed
\end{proof}

\subsection{The main result}

\begin{theorem}[Ruin with a general finite premium flow]
\label{thm:main}
Let Assumptions~\ref{ass:env}--\ref{ass:contraction} hold and $F\in\cD\cap\cL$. Thus $J_F^->0$ is presupposed and $F\in\cD\cap\cA$. Let $\hat C$ be nondecreasing with $\hat C(0)=0$ and $\hat C(\infty)<\infty$ a.s. Then:
\begin{enumerate}[label=\textup{(\roman*)},leftmargin=2.2em]
\item $\psi(u)\le\bbp(\mathbf D(\infty)>u)$ for every $u>0$;
\item the lower bounds
\begin{equation}
\label{eq:main_lower}
\liminf_{u\to\infty}\frac{\psi(u)}{\Sigma(u)}\ge1,
\qquad
\liminf_{u\to\infty}
\frac{\bbp(\mathbf D(\infty)>u)}{\Sigma(u)}\ge1,
\qquad
\Sigma(u)\sim\widetilde\Sigma(u)
\end{equation}
hold;
\item the full asymptotic equivalence is unconditional:
\begin{equation}
\label{eq:main}
\psi(u)\sim\bbp(\mathbf D(\infty)>u)
\sim\Sigma(u)\sim\widetilde\Sigma(u).
\end{equation}
\end{enumerate}
\end{theorem}

\begin{proof}
\textbf{Step 1 (discretization).} On each interval between consecutive
claim times the claim sum is constant and $\hat C$ is nondecreasing. It is therefore enough to inspect the left endpoints and the downward jumps at the claim times. Since the jump at $\tau_k$ is nonpositive,
\begin{equation}
\label{eq:discrete}
\psi(u)=\bbp\Bigl(\sup_{k\ge1}\Bigl[\sum_{i=1}^{k}X_i\Pi_i
-\hat C(\tau_k)\Bigr]>u\Bigr).
\end{equation}
Nonnegativity of $\hat C$ and monotonicity of the partial claim sums give the pointwise inequality in (i).

\textbf{Step 2 (lower bound).} Fix $K\in\bbn$, $\eta\in(0,1)$, $T>0$, and
$M>1$, and define
\begin{equation*}
A_k:=\{X_k\Pi_k-\hat C(\infty)>u\},\qquad k=1,\dots,K .
\end{equation*}
Then $A_k$ is contained in the ruin event at time $\tau_k$. Bonferroni's inequality gives
\begin{equation}
\label{eq:bonferroni}
\psi(u)\ge\sum_{k\le K}\bbp(A_k)
-\sum_{1\le j<k\le K}\bbp(A_j\cap A_k).
\end{equation}
Each intersection is contained in $\{X_j\Pi_j>u,\ X_k\Pi_k>u\}$, so Lemma~\ref{lem:H1} and Lemma~\ref{lem:uniform} show that the second sum is $o(\Sigma(u))$ for fixed $K$.

For the first sum, \eqref{eq:h_condition} yields
\begin{multline}
\label{eq:Ak}
\bbp(A_k)\ge(1-\bar\eps(u/M))\,
\bbe\Bigl[h_k(W_k)
\bar F\Bigl(\frac{u+\hat C(\infty)}{\Pi_k}\Bigr)
\Ind_{\{\Pi_k\le M\}}\Bigr]\\
\ge(1-\bar\eps(u/M))
\Bigl[\bbe\bigl[h_k(W_k)
\bar F(u/\Pi_k+T/\eta)\bigr]
-\bar h(I_2+I_3+I_4)\Bigr],
\end{multline}
where
\begin{align*}
I_2&=\bbe[\bar F(u/\Pi_k)\Ind_{\{\hat C(\infty)>T\}}],&
I_3&=\bbe[\bar F(u/\Pi_k)\Ind_{\{\Pi_k<\eta\}}],\\
I_4&=\bbe[\bar F(u/\Pi_k)\Ind_{\{\Pi_k>M\}}]. &&
\end{align*}
The Potter argument from Lemma~\ref{lem:uniform} gives
\begin{align*}
I_2&\le C_*\bar F(u)\,
\bbe[(\Pi_k^{p_1}+\Pi_k^{p_2})\Ind_{\{\hat C(\infty)>T\}}]
+o(\bar F(u)),\\
I_3&\le2C_*\bar F(u)\eta^{p_1},\\
I_4&\le C_*\bar F(u)\,
\bbe[(\Pi_k^{p_1}+\Pi_k^{p_2})\Ind_{\{\Pi_k>M\}}]
+o(\bar F(u)).
\end{align*}
Here the $o(\bar F(u))$ terms arise from $\bbp(\Pi_k>u/x_1)$ (with $x_1$ as in Lemma~\ref{lem:uniform}). Dominated convergence and $\hat C(\infty)<\infty$ a.s.\ imply that, for fixed $K$,
\begin{equation}
\label{eq:eta_T_M}
\max_{k\le K}\limsup_{u\to\infty}\frac{I_2+I_3+I_4}{\bar F(u)}
\le\varsigma_K(\eta,T,M)
\xrightarrow[\eta\to0,\ T\to\infty,\ M\to\infty]{}0 .
\end{equation}

Since $F\in\cL$, for $b=T/\eta$ and $\delta_M(u):=\sup_{y\ge u/M}(1-\bar F(y+b)/\bar F(y))\to0$,
\begin{equation}
\label{eq:I1}
\bbe[h_k(W_k)\bar F(u/\Pi_k+b)]
\ge(1-\delta_M(u))\,\bbe[h_k(W_k)\bar F(u/\Pi_k)]
-\bar h I_4 .
\end{equation}
Combining \eqref{eq:bonferroni}--\eqref{eq:I1}, using Lemma~\ref{lem:tail_representation}, and summing over $k\le K$ give a finite constant $C_K$ such that
\begin{equation*}
\liminf_{u\to\infty}\frac{\psi(u)}{\Sigma(u)}
\ge1-\frac{C\rho^{K+1}}{(1-\rho)c_*}
-C_K\varsigma_K(\eta,T,M).
\end{equation*}
The constant depends on the tail estimates, not on $u$. Let $\eta\to0$, $T,M\to\infty$, and then $K\to\infty$ to obtain the first inequality in \eqref{eq:main_lower}. Since $\psi(u)\le\bbp(\mathbf D(\infty)>u)$ by (i), the second inequality follows directly from the first. The tail equivalence is Lemma~\ref{lem:tail_representation}.

\textbf{Step 3 (upper bound and completion).}
Proposition~\ref{prop:aggregate_upper} gives $\limsup_u\bbp(\mathbf D(\infty)>u)/\Sigma(u)\le1$; together with the second inequality in \eqref{eq:main_lower}, this yields $\bbp(\mathbf D(\infty)>u)\sim\Sigma(u)$. The sandwich in (i) and the first inequality in \eqref{eq:main_lower} now prove \eqref{eq:main}.
\smartqed\qed
\end{proof}

\begin{corollary}[Regularly varying claims]
\label{cor:RV}
Let the hypotheses of Theorem~\ref{thm:main} hold and suppose in addition that $F\in\cR_{-\alpha}$ for some $\alpha>0$. Then
\begin{equation*}
\psi(u)\sim\bbp(\mathbf D(\infty)>u)\sim
\bar F(u)\sum_{i\ge1}\bbe\bigl[h_i(W_i)\,\Pi_i^{\alpha}\bigr].
\end{equation*}
\end{corollary}

\begin{proof}
For each $i$, $\bar F(u/\Pi_i)/\bar F(u)\to\Pi_i^\alpha$ a.s. On $\{\Pi_i\le u/x_1\}$,
\begin{equation*}
h_i(W_i)\frac{\bar F(u/\Pi_i)}{\bar F(u)}
\le \bar h C_*(\Pi_i^{p_1}+\Pi_i^{p_2}),
\end{equation*}
whose expectation is at most $2\bar h C_*\rho^i$. The contribution of the complementary events is at most $\bar h\sum_i\bbp(\Pi_i>u/x_1)=O(u^{-p_2})=o(\bar F(u))$. Dominated convergence with respect to the product of the counting measure and $\bbp$ therefore gives $\widetilde\Sigma(u)\sim\bar F(u)\sum_i\bbe[h_i(W_i)\Pi_i^\alpha]$. Theorem~\ref{thm:main} completes the proof.
\smartqed\qed
\end{proof}

\begin{remark}[Interpretation]
A finite nondecreasing premium flow does not change the leading term of insurance-dominated ruin. No negative moments of $W_i$ and no moments of $\hat C(\infty)$ are used. The second-order expansion sometimes suggested by this first-order insensitivity is only a heuristic for the lower endpoint of the numerical sandwich; see Section~\ref{sec:second_order}.
\end{remark}

\section{Financial dominance: a shift of the exponent instead of
log-corrections}
\label{sec:financial}

In this section the role of the heavy factor is played by the discount factors. To separate the effect studied here from dependence effects, we adopt simpler hypotheses.

\begin{assumption}[Financial dominance]
\label{ass:B}
The variables $\{W_i\}_{i\ge1}$ are i.i.d.\ (the common law denoted $W$), $\{X_i\}_{i\ge1}$ are i.i.d., nonnegative, independent of $\{W_i\}$. Moreover:
\begin{enumerate}[label=\textup{(\alph*)},leftmargin=2.2em]
\item $\bbp(W>x)=(x_m/x)^{\beta}$ for $x\ge x_m$, where $\beta>0$,
$x_m>0$ (exact Pareto tail);
\item $\bbe[X^{\beta+\eps}]<\infty$ for some $\eps>0$ and
$\bbp(X>0)>0$;
\item $\bbe[W^{\alpha}]<1$ for some $\alpha\in(0,\beta)$.
\end{enumerate}
\end{assumption}

\begin{remark}
The independence requirement on $\{W_i\}$ in Assumption~\ref{ass:B} is a substantive restriction: with non-stationary $\xi$ and random $\tau_i$ the factors are in general dependent. If $\xi$ is a L\'evy process and the $\theta_i$ are i.i.d., then the increments over the interclaim intervals are i.i.d.; this includes exponential $\theta_i$ and hence Poisson arrivals, as well as deterministic equal interclaim times. For deterministic but distinct $\theta_i$, the factors are independent but not identically distributed. The tail conditions in Assumption~\ref{ass:B}(a)--(c) must, of course, be checked separately. Further, condition (c) implies $\bbe[\log W]\le\alpha^{-1}\log\bbe[W^\alpha]<0$ by Jensen's inequality, so a separate assumption $\bbe[\log W]<0$ is redundant, and $\Pi_i\to0$ a.s.\ and $\mathbf D(\infty)<\infty$ a.s.\ (for $\alpha\le1$: $\bbe[\mathbf D(\infty)^\alpha]
\le\bbe[X^\alpha]\sum_i\bbe[W^\alpha]^i<\infty$).
\end{remark}

\subsection{The tail of a finite product: logarithmic corrections}

\begin{proposition}[Exact tail of a product]
\label{prop:product}
Let $W_1,\dots,W_n$ be independent, $\bbp(W_j>x)=(x_{m,j}/x)^{\beta}$ for $x\ge x_{m,j}$, and $P_n:=\prod_{j\le n}x_{m,j}$. Then for all $x\ge P_n$
\begin{equation}
\label{eq:exact_product}
\bbp\Bigl(\prod_{j=1}^{n}W_j>x\Bigr)
=\Bigl(\frac{P_n}{x}\Bigr)^{\beta}
\sum_{k=0}^{n-1}\frac{1}{k!}\Bigl(\beta\ln\frac{x}{P_n}\Bigr)^{k},
\end{equation}
and, in particular, for fixed $n$ and $x\to\infty$,
\begin{equation}
\label{eq:product_asymp}
\bbp\Bigl(\prod_{j=1}^{n}W_j>x\Bigr)
\sim\frac{\beta^{\,n-1}P_n^{\,\beta}}{(n-1)!}\;x^{-\beta}\,(\ln x)^{\,n-1}.
\end{equation}
\end{proposition}

\begin{proof}
The variables $E_j:=\log(W_j/x_{m,j})$ are exponential with parameter $\beta$ and independent. Hence $\prod_jW_j=P_n\,e^{S_n}$, where $S_n=\sum_{j\le n}E_j$ has the Erlang distribution with parameters $(n,\beta)$. Thus for $t=\ln(x/P_n)\ge0$, $\bbp(\prod_jW_j>x)=\bbp(S_n>t) =e^{-\beta t}\sum_{k<n}(\beta t)^k/k!$, which is \eqref{eq:exact_product}. The asymptotics
\eqref{eq:product_asymp} is obtained by isolating the term $k=n-1$ and
using $\ln(x/P_n)\sim\ln x$.
\smartqed\qed
\end{proof}

\begin{remark}
\label{rem:nonuniform}
For $n=2$, $x_{m,j}=1$, formula \eqref{eq:exact_product} gives $x^{-\beta}(1+\beta\ln x)$, the basic two-factor logarithmic correction. It is essential that in \eqref{eq:exact_product} the logarithm is taken of $x/P_n$, not of $x$: for $x_m<1$ the correction $-n\ln x_m$ is linear in $n$ and, for fixed $n$, is absorbed into $o(1)$, but becomes decisive when $n$ grows with $x$. It is the non-uniformity of
\eqref{eq:product_asymp} in $n$ that makes the termwise summation of the
series $\sum_n\bbp(X_n\Pi_n>x)$ with a preserved form $x^{-\beta}\cdot\text{polylog}$ impossible.
\end{remark}

\subsection{The Cram\'er root exists automatically}

\begin{proposition}[Existence and uniqueness of $\kappa$]
\label{prop:kappa}
Under Assumption~\ref{ass:B}, the function $\Lambda(s):=\log\bbe[W^{s}]$ is finite and strictly convex on $(-\infty,\beta)$, $\Lambda(0)=0$, $\Lambda(\alpha)<0$, and $\Lambda(s)\to+\infty$ as $s\uparrow\beta$. Consequently, there is a unique $\kappa\in(\alpha,\beta)$ with
\begin{equation}
\label{eq:kappa}
\bbe\bigl[W^{\kappa}\bigr]=1,
\end{equation}
and moreover $\Lambda'(\kappa)>0$ and $\bbe[W^{\kappa}\log^{+}W]<\infty$.
\end{proposition}

\begin{proof}
Finiteness for $s<0$ follows from $W\ge x_m>0$; for $s\in[0,\beta)$, from $\bbe[W^s]=\frac{\beta}{\beta-s}x_m^{s}<\infty$. Strict convexity is the standard property of the log-moment-generating function of a non-degenerate variable. Divergence: $\bbe[W^s]=\frac{\beta}{\beta-s}x_m^{s}\to\infty$ as $s\uparrow\beta$. By the intermediate value theorem a root exists; by strict convexity and $\Lambda(0)=0$ it is unique in $(0,\beta)$ and lies to the right of $\alpha$, since $\Lambda(\alpha)<0$. From $\Lambda(0)=\Lambda(\kappa)=0$ and strict convexity, $\Lambda'(\kappa)>0$. Finally, $\bbe[W^{\kappa}\log^{+}W]<\infty$, since $\kappa<\beta$ and $\log^+w\le C_{\eps'}w^{\eps'}$ for $\kappa+\eps'<\beta$.
\smartqed\qed
\end{proof}

\begin{theorem}[Logarithmic lower bound]
\label{thm:lower_kappa}
Under Assumption~\ref{ass:B},
\begin{equation}
\label{eq:log_lower}
\liminf_{x\to\infty}\frac{\log\bbp\bigl(\mathbf D(\infty)>x\bigr)}{\log x}
\ge-\kappa,
\end{equation}
where $\kappa\in(\alpha,\beta)$ is the root of \eqref{eq:kappa}.
\end{theorem}

\begin{proof}
Let $S_n=\sum_{j\le n}\log W_j$ be the random walk with $\bbe[\log W]=\Lambda'(0)<0$ and rate function $I(a)=\sup_{s}\{sa-\Lambda(s)\}$. Put $a^{*}:=\Lambda'(\kappa)>0$; then $I(a^{*})=\kappa a^{*}-\Lambda(\kappa)=\kappa a^{*}$.

Since $\Lambda$ is finite in a neighborhood of $\kappa$, Cram\'er's theorem applies to the open interval $(a^*,\infty)$. Using the continuity of $I$ at $a^*$, for any $\eta>0$ there is $n_0$ such that for $n\ge n_0$
\begin{equation*}
\bbp\bigl(S_n>na^{*}\bigr)
\ge\exp\bigl\{-n\bigl(\kappa a^{*}+\eta\bigr)\bigr\}.
\end{equation*}

Choose $\delta_0>0$ with $\bbp(X>\delta_0)>0$ and put $n=n(x):=\lceil\log(x/\delta_0)/a^{*}\rceil$. Since $X_{n}$ is independent of $\Pi_{n}$ and $na^{*}\ge\log(x/\delta_0)$,
\begin{align*}
\bbp\bigl(\mathbf D(\infty)>x\bigr)
&\ge\bbp\bigl(X_{n}\Pi_{n}>x\bigr)\\
&\ge\bbp\bigl(X>\delta_0\bigr)\,
\bbp\bigl(S_{n}>\log(x/\delta_0)\bigr)\\
&\ge\bbp(X>\delta_0)\,e^{-n(\kappa a^{*}+\eta)} .
\end{align*}
Taking logarithms, dividing by $\log x$ and using $n(x)\le\log(x/\delta_0)/a^{*}+1$, we get $\liminf_x\log\bbp(\mathbf D(\infty)>x)/\log x
\ge-(\kappa a^{*}+\eta)/a^{*}$. It remains to send $\eta\to0$.
\smartqed\qed
\end{proof}

\begin{corollary}[No slowly varying correction at the index $\beta$]
\label{cor:no_polylog}
Under Assumption~\ref{ass:B}, for every slowly varying function $\ell$,
\begin{equation*}
\frac{\bbp(\mathbf D(\infty)>x)}{x^{-\beta}\ell(x)}\longrightarrow\infty,
\qquad x\to\infty .
\end{equation*}
In particular, no polylogarithmic correction at the index $\beta$ can give the tail order of $\mathbf D(\infty)$.
\end{corollary}

\begin{proof}
By Theorem~\ref{thm:lower_kappa}, for any $\eps'>0$ and large $x$, $\bbp(\mathbf D(\infty)>x)\ge x^{-\kappa-\eps'}$. Choosing $\eps'=(\beta-\kappa)/2$ gives $\bbp(\mathbf D(\infty)>x)/(x^{-\beta}\ell(x))
\ge x^{(\beta-\kappa)/2}/\ell(x)\to\infty$ by slow variation.
\smartqed\qed
\end{proof}

\begin{theorem}[Exact asymptotics: Kesten--Goldie theory]
\label{thm:goldie}
Under Assumption~\ref{ass:B}, the variable $D:=\mathbf D(\infty)$ satisfies the stochastic fixed-point equation $D\overset{d}{=}W(X+D')$, where $D'$ is an independent copy of $D$ and $(X,W)$ is independent of $D'$. Moreover,
\begin{equation}
\label{eq:goldie}
\bbp\bigl(\mathbf D(\infty)>x\bigr)\sim C_\infty\,x^{-\kappa},
\qquad
C_\infty=\frac{\bbe\bigl[(W(X+D'))^{\kappa}-(WD')^{\kappa}\bigr]}
{\kappa\,\bbe\bigl[W^{\kappa}\log W\bigr]}\in(0,\infty).
\end{equation}
\end{theorem}

\begin{proof}
Singling out the first term, $\mathbf D(\infty)=W_1X_1+W_1\sum_{i\ge2}X_i\prod_{2\le j\le i}W_j =W_1(X_1+D')$, where $D'\overset{d}{=}D$ is independent of $(X_1,W_1)$. This is the affine recurrence equation $D\overset{d}{=}AD+Q$ with $A=W$, $Q=WX$. We check the conditions of the Kesten--Goldie theorem
\cite{Kesten1973,Goldie1991} (in the form of
\cite[Thm.~2.4.4]{BDM}): $\bbe[A^{\kappa}]=1$ and
$\bbe[A^{\kappa}\log^{+}A]<\infty$ by Proposition~\ref{prop:kappa}; $\bbe[Q^{\kappa}]=\bbe[W^{\kappa}]\bbe[X^{\kappa}]<\infty$, since $\kappa<\beta<\beta+\eps$; the law of $\log A=\log W$ is non-lattice, being absolutely continuous; finally, $\bbp(Ax+Q=x)<1$ for all $x$. The numerator of $C_\infty$ equals $\bbe[W^{\kappa}]\,\bbe\bigl[(X+D')^{\kappa}-(D')^{\kappa}\bigr]$ by independence. Its finiteness follows from $\bbe[D^{q}]<\infty$ for $q<\kappa$ --- the latter holds by Minkowski's inequality (for $q\ge1$; by subadditivity for $q<1$) applied to the series $D=\sum_{i\ge1}X_i\Pi_i$, since $\bbe[W^{q}]<1$ for $q<\kappa$ by the convexity of $\Lambda$: for $\kappa\le1$, $(X+D')^{\kappa}-(D')^{\kappa}\le X^{\kappa}$; for $\kappa>1$, $(X+D')^{\kappa}-(D')^{\kappa}\le\kappa X(X+D')^{\kappa-1}
\le C_\kappa\bigl(X^{\kappa}+X(D')^{\kappa-1}\bigr)$,
and $\bbe[X(D')^{\kappa-1}]=\bbe X\,\bbe[D^{\kappa-1}]<\infty$. Moreover, the integrand $(X+D')^{\kappa}-(D')^{\kappa}$ is nonnegative and is strictly positive on $\{X>0\}$, an event of positive probability. Hence the numerator is positive (with the difference taken under the expectation sign), while the denominator $\kappa\Lambda'(\kappa)>0$ by Proposition~\ref{prop:kappa}.
\smartqed\qed
\end{proof}

\begin{remark}[Mechanism]
\label{rem:mechanism}
Theorems~\ref{thm:lower_kappa} and~\ref{thm:goldie} explain where the logarithmic corrections of Proposition~\ref{prop:product} ``go''. As $x\to\infty$, the main contribution to $\bbp(\mathbf D(\infty)>x)$ comes from the terms with numbers $n\approx\log x/\Lambda'(\kappa)$, i.e.\ the number of ``moderately large'' factors grows proportionally to $\ln x$. Naive summation of the termwise asymptotics \eqref{eq:product_asymp} with constants $C_n=x_m^{n\beta}\beta^{n-1}/(n-1)!$ formally gives $\sum_nC_n(\ln x)^{n-1}=x_m^{\beta}\,x^{\beta x_m^{\beta}}$, i.e.\ already a \emph{power}, not a logarithmic, correction; the true answer $x^{-\kappa}$ is even heavier, since for $n\sim c\ln x$ one must account for the term $-n\ln x_m$ inside the logarithm (Remark~\ref{rem:nonuniform}).
\end{remark}

\subsection{A positive result: one factor with the smallest tail index}

\begin{theorem}[One heavy factor with the smallest tail index]
\label{thm:one_heavy}
Let $\{W_i\}_{i\ge1}$ be independent and strictly positive a.s., and let $\{X_i\}_{i\ge1}$ be independent, nonnegative, and independent of $\{W_i\}$. Suppose there are $j_0\in\bbn$ and $\eps>0$ such that
\begin{enumerate}[label=\textup{(\alph*)},leftmargin=2.2em]
\item $\bbp(W_{j_0}>x)=x^{-\beta}\ell(x)$ with a slowly varying $\ell$
  \textup{(}i.e.\ $W_{j_0}\in\cR_{-\beta}$\textup{)};
\item $\sup_{i\ne j_0}\bbe\bigl[W_i^{\beta+\eps}\bigr]\le\rho_\beta<1$
and $\sup_i\bbe\bigl[X_i^{\beta+\eps}\bigr]<\infty$;
\item $\bbp(X_i>0)>0$ for at least one $i\ge j_0$ \textup{(}otherwise
$Z\equiv0$ and the statement degenerates\textup{)}.
\end{enumerate}
Then, with
\begin{equation*}
Z:=\Pi_{j_0-1}\sum_{i\ge j_0}X_i\prod_{j_0<l\le i}W_l,
\end{equation*}
one has $0<\bbe[Z^{\beta}]$ and $\bbe[Z^{\beta+\eps}]<\infty$, and
\begin{equation}
\label{eq:one_heavy}
\bbp\bigl(\mathbf D(\infty)>x\bigr)
\sim\bbe\bigl[Z^{\beta}\bigr]\;\bbp\bigl(W_{j_0}>x\bigr).
\end{equation}
\end{theorem}

\begin{proof}
Write $\mathbf D(\infty)=R+W_{j_0}Z$, where $R=\sum_{i<j_0}X_i\Pi_i$; the equality is verified by factoring $W_{j_0}$ out of all terms with $i\ge j_0$ (for $i=j_0$ the empty product equals $1$). The variables $R$ and $Z$ are independent of $W_{j_0}$.

\emph{Finiteness of the moment.} Let first $q:=\beta+\eps\ge1$. By
Minkowski's inequality and the independence of the factors,
\begin{multline*}
\bigl\|Z\bigr\|_{q}
\le\bigl\|\Pi_{j_0-1}\bigr\|_{q}\sum_{i\ge j_0}\bigl\|X_i\bigr\|_{q}
\prod_{j_0<l\le i}\bigl\|W_l\bigr\|_{q}\\
\le\bigl\|\Pi_{j_0-1}\bigr\|_{q}\,\sup_i\|X_i\|_q
\sum_{i\ge j_0}\rho_\beta^{(i-j_0)/q}<\infty .
\end{multline*}
For $q<1$ the same follows from the subadditivity of $t\mapsto t^{q}$. Further, $\bbe[R^{q}]<\infty$ as a moment of a finite sum of variables with finite $q$-th moments.

By Breiman's theorem \cite{Breiman1965} (in the form: $V\in\cR_{-\beta}$, $Z\ge0$ independent of $V$, $\bbe[Z^{\beta+\eps}]<\infty$) we get $\bbp(W_{j_0}Z>x)\sim\bbe[Z^{\beta}]\,\bbp(W_{j_0}>x)$. Moreover, by Markov's inequality $\bbp(R>\delta x)\le(\delta x)^{-q}\bbe[R^{q}] =o\bigl(x^{-\beta}\ell(x)\bigr)$, since $x^{-\eps}/\ell(x)\to0$ for a slowly varying $\ell$.

For any $\delta\in(0,1)$,
\begin{equation*}
\bbp\bigl(W_{j_0}Z>x\bigr)
\le\bbp\bigl(\mathbf D(\infty)>x\bigr)
\le\bbp\bigl(W_{j_0}Z>(1-\delta)x\bigr)+\bbp\bigl(R>\delta x\bigr).
\end{equation*}
Dividing by $\bbp(W_{j_0}>x)$ and using regular variation ($\bbp(W_{j_0}>(1-\delta)x)/\bbp(W_{j_0}>x)\to(1-\delta)^{-\beta}$), we get $\bbe[Z^\beta]\le\liminf\le\limsup\le(1-\delta)^{-\beta}\bbe[Z^\beta]$; it remains to send $\delta\downarrow0$.
\smartqed\qed
\end{proof}

\begin{remark}
Theorem~\ref{thm:one_heavy} covers one heavy factor with the smallest tail index. Other factors may be heavy only with strictly larger indices, which is expressed by their higher-moment condition. No assertion is made for two or more factors sharing the minimal index: already the product of two independent Pareto factors then has an extra logarithm (Proposition~\ref{prop:product}). Strict positivity of all $W_i$ ensures $\bbe[Z^\beta]>0$. The uniform bound $\sup_{i\ne j_0}\bbe[W_i^{\beta+\eps}]<1$ is a convenient sufficient condition: it gives geometric summability of the moments and hence $\bbe[Z^{\beta+\eps}]<\infty$. Only this summability, rather than the uniform bound itself, is essential for the argument.
\end{remark}

\section{The subcritical and critical cases}
\label{sec:critical}

For an exact Pareto tail, Proposition~\ref{prop:kappa} forces the Cram\'er root below the tail index. For a general regularly varying tail, $\bbe[W^\beta]$ can be finite. The following transformation is used in both remaining regimes.

\begin{lemma}[Additive-term transformation]
\label{lem:additive_transform}
Let $D\ge0$ solve $D\overset d=W(X+D')$, where $D'$ is an independent copy of $D$ and $(W,X)$ is independent of $D'$. Assume additionally that $X$ is independent of $W$. Define $R:=X+D$ with $X$ independent of $D$. Then
\begin{equation}
\label{eq:R_fixed_point}
R\overset d=X+WR',
\end{equation}
where $R'$ is an independent copy of $R$ independent of $(X,W)$. Moreover, if $\bbp(R>x)\sim H(x)$ for some $H\in\cR_{-\varrho}$, $\varrho>0$, and $\bbp(X>x)=o(H(x))$, then $\bbp(D>x)\sim H(x)$.
\end{lemma}

\begin{proof}
Let $(W,X')$ be the pair in $D\overset d=W(X'+D')$ and let $X$ be a copy of $X'$ independent of $(W,X',D')$. Since $X'\perp W$, $W(X'+D')\overset d=D$ and is independent of $X$; hence $X+W(X'+D')\overset d=X+D=R$, while $R':=X'+D'\overset d=R$ is independent of $(X,W)$.

For the tail transfer, nonnegativity gives, for $\delta\in(0,1)$,
\begin{equation}
\label{eq:RD_sandwich}
\bbp(D>x)\le\bbp(R>x)
\le\bbp(D>(1-\delta)x)+\bbp(X>\delta x).
\end{equation}
Thus $\limsup_x\bbp(D>x)/H(x)\le1$ and $\liminf_x\bbp(D>x)/H(x)\ge(1-\delta)^\varrho$. Let $\delta\downarrow0$.
\smartqed\qed
\end{proof}

\begin{theorem}[Subcritical multiplicative factor]
\label{thm:subcritical}
Let $\{W_i\}$ and $\{X_i\}$ be independent i.i.d.\ sequences, with $W>0$, $X\ge0$, and $\bbp(X>0)>0$. Suppose $W\in\cR_{-\beta}$, $\bbe[W^\beta]<1$, $\bbe[X^{\beta+\eps}]<\infty$ for some $\eps>0$, and, for an independent copy $W'$ of $W$,
\begin{equation}
\label{eq:convolution_equivalence}
\bbp(WW'>x)\sim2\bbe[W^\beta]\,\bbp(W>x).
\end{equation}
Thus the law of $\log W$ is convolution equivalent. Then
\begin{equation}
\label{eq:subcritical_tail}
\bbp(\mathbf D(\infty)>x)\sim
\frac{\bbe[(X+\mathbf D(\infty))^\beta]}{1-\bbe[W^\beta]}\,\bbp(W>x),
\end{equation}
where $X$ in the numerator is independent of $\mathbf D(\infty)$.
\end{theorem}

\begin{proof}
Apply \cite[Cor.~3.3]{DamekDyszewski2018} to \eqref{eq:R_fixed_point} with $A=W$ and $B=X$. Condition \eqref{eq:convolution_equivalence} is its convolution-equivalence assumption. By Markov's inequality and regular variation, $\bbp(X>x)=o(\bbp(W>x))$, so $c_B=0$, and $\bbp(W>x,X>x)\le\bbp(X>x)=o(\bbp(W>x))$. It follows that $\bbp(R>x)\sim\bbe[R^\beta](1-\bbe[W^\beta])^{-1}\bbp(W>x)$. This moment is finite by the contraction and the claim-moment assumption, and is positive because $\bbp(X>0)>0$. Lemma~\ref{lem:additive_transform} therefore transfers the asymptotics to $D$. Finally, $R=X+D$ in distribution with $X$ independent of $D$.
\smartqed\qed
\end{proof}

For the critical theorem, define the tilted distribution by $F_\kappa(\diff y)=e^{\kappa y}\bbp(\log W\in\diff y)$ and put
\begin{equation*}
m(y):=\int_0^y\bigl[F_\kappa(-t)+\bar F_\kappa(t)\bigr]\diff t,
\qquad
\widetilde m(y):=\int_0^y\bar F_\kappa(t)\diff t .
\end{equation*}
Since $F_\kappa(-t)\le e^{-\kappa t}$ for $t\ge0$, the two functions differ by a bounded term. If $a<1$, or $a=1$ and $\int_1^\infty\ell(y)y^{-1}\diff y=\infty$, both tend to infinity, so that $m(y)\sim\widetilde m(y)$, and both are $O(y)$. If $a=1$ and the integral converges, the tilted mean is finite and the Kesten--Goldie theorem applies instead. When $a\le1/2$ in the next statement, we use the Caravenna--Doney condition
\begin{equation}
\label{eq:CD_condition}
\lim_{\delta\downarrow0}\limsup_{y\to\infty}
y\bar F_\kappa(y)\int_1^{\delta y}
\frac{1}{t\bar F_\kappa(t)^2}\,F_\kappa(y-\diff t)=0,
\end{equation}
which is condition (9) of \cite{Kevei2016}. It is not needed for $a\in(1/2,1]$.

\begin{theorem}[Critical multiplicative factor]
\label{thm:critical}
Let $\{W_i\}$ and $\{X_i\}$ be independent i.i.d.\ sequences, with $W>0$, $X\ge0$, and $\bbp(X>0)>0$. Suppose that, for some $\kappa>0$ and $a\in(0,1]$:
\begin{enumerate}[label=\textup{(\alph*)},leftmargin=2.2em]
\item $\bbe[W^\kappa]=1$ and the law of $\log W$ is non-arithmetic;
\item $\bar F_\kappa(y)=\ell(y)y^{-a}$, where $\ell$ is slowly varying and,
if $a=1$, $\int_1^\infty\ell(y)y^{-1}\diff y=\infty$
  \textup{(}equivalently, $\bbe[W^\kappa\log^+W]=\infty$\textup{)};
\item if $a\le1/2$, then \eqref{eq:CD_condition} holds;
\item $\bbe[X^\nu]<\infty$ for some $\nu>\kappa$.
\end{enumerate}
Then, with $C_a:=[\Gamma(a)\Gamma(2-a)]^{-1}$,
\begin{equation}
\label{eq:critical_tail}
\lim_{x\to\infty}m(\ln x)x^\kappa\bbp(\mathbf D(\infty)>x)
=\frac{C_a}{\kappa}\,
\bbe\bigl[(X+WR')^\kappa-(WR')^\kappa\bigr]\in(0,\infty),
\end{equation}
where $R'$ has the law of $X+\mathbf D(\infty)$ (with an independent copy of $X$ in that representation) and is independent of the outer pair $(X,W)$. The same formula holds with $\widetilde m$ in place of $m$.
\end{theorem}

\begin{proof}
Apply \cite[Thm.~1]{Kevei2016} to \eqref{eq:R_fixed_point}. Its additive term is $X$, and its moment condition is exactly (d). Nondegeneracy follows from $\bbp(X>0)>0$ and the non-arithmetic assumption. This gives
\eqref{eq:critical_tail} for $R$ and then, by the argument below, for $D$.

To verify the constant directly, note first that strict convexity gives $\bbe[W^q]<1$ for $0<q<\kappa$. Minkowski's inequality for $q\ge1$, or subadditivity for $q<1$, applied to the series for $D$ therefore yields $\bbe[D^q]<\infty$, and hence $\bbe[(R')^q]<\infty$. If $\kappa\le1$, the integrand in the numerator is at most $X^\kappa$, which is integrable by (d). If $\kappa>1$,
\begin{equation*}
(X+WR')^\kappa-(WR')^\kappa
\le C_\kappa\bigl(X^\kappa+X(WR')^{\kappa-1}\bigr).
\end{equation*}
Here $\bbe X<\infty$, $\bbe[W^{\kappa-1}]<\infty$, and $\bbe[(R')^{\kappa-1}]<\infty$, so independence makes the right-hand side integrable. Thus the numerator is finite. Its integrand is nonnegative and is strictly positive on $\{X>0\}$, hence the numerator is positive.

Since $m(y)=O(y)$, we have $m(\ln x)=O(\ln x)$ and therefore
\begin{equation*}
\frac{x^{-\nu}}{x^{-\kappa}/m(\ln x)}
=x^{-(\nu-\kappa)}m(\ln x)=o(1).
\end{equation*}
Thus $\bbp(X>x)=O(x^{-\nu})=o(x^{-\kappa}/m(\ln x))$. Lemma~\ref{lem:additive_transform} transfers the tail from $R$ to $D$. The one-sided function $\widetilde m$ may be used because $m(y)\sim\widetilde m(y)$. The transformation also explains why no moment $\bbe[(WX)^\nu]<\infty$ is required: the additive term in
\eqref{eq:R_fixed_point} is $X$, not $WX$.
\smartqed\qed
\end{proof}

Theorems~\ref{thm:subcritical} and~\ref{thm:critical} use an i.i.d.\ recurrence. They do not assert corresponding exact asymptotics for general non-homogeneous factors.

\section{Numerical methods and experiments}
\label{sec:numerics}

For each quantity below either an exact method or a standard error is indicated. The scripts for the fixed-point and direct-simulation calculations are provided in \texttt{numerics/}.

\subsection{Insurance dominance}
\label{subsec:num_insurance}

\textbf{Model.} $X_i$ are i.i.d.\ Pareto, independent of $\cE$,
$\bar F(x)=x^{-2}$ for $x\ge1$ (so $J_F^-=J_F^+=2$); $\theta_i\equiv1$ (a deterministic, \emph{non}-Poisson stream); $\xi(t)=\mu t+\sigma B(t)$, $\mu=0.5$, $\sigma=0.3$; $c\equiv1$; $h_i\equiv1$.

\textbf{Verification of the assumptions.}
$\bbe[W^{q}]=e^{-q\mu+q^{2}\sigma^{2}/2}<1$ for $0<q<2\mu/\sigma^{2}=11.11$. Take $p_1=1.5$ ($\bbe[W^{1.5}]=0.52270$) and $p_2=3.1$ ($\bbe[W^{3.1}]=0.32708$); then $p_1<J_F^-=J_F^+=2<p_2$ and $p_2>1$, and Assumption~\ref{ass:contraction} holds with $\rho=\max\{0.52270,0.32708\}=0.52270$. Assumption~\ref{ass:premium}: $C_P=1$, $\gamma=p_2\mu-p_2^{2}\sigma^{2}/2=1.11755>0$.

\textbf{Method 1 (exact quadrature).} Since
$\log\Pi_i\sim\mathcal N(-\mu i,\sigma^{2}i)$, for $\bar F(x)=x^{-\alpha_X}$, $x\ge1$, there is a closed form
\begin{multline}
\label{eq:closed_form}
\bbp\bigl(X_i\Pi_i>u\bigr)
=\bar\Phi\Bigl(\frac{\ln u+\mu i}{\sigma\sqrt i}\Bigr)\\
+u^{-\alpha_X}e^{-\alpha_X\mu i+\alpha_X^{2}\sigma^{2}i/2}\,
\bar\Phi\Bigl(\frac{-\ln u-\mu i+\alpha_X\sigma^{2}i}{\sigma\sqrt i}\Bigr),
\end{multline}
allowing one to compute $\Sigma(u)$ to machine precision at any $u$ (the series is truncated by Lemma~\ref{lem:uniform}: the remainder after $K$ terms is at most $C\rho^{K+1}(1-\rho)^{-1}\bar F(u)$; the remainder of the exact series \eqref{eq:closed_form} beyond $K=400$ equals $2.80\cdot10^{-147}$ at $u=10^{2}$ and $2.80\cdot10^{-151}$ at $u=10^{4}$). Asymptotically $\Sigma(u)\sim\bigl(\sum_i\bbe[\Pi_i^{2}]\bigr)u^{-2} =0.78709\,u^{-2}$, where $\bbe[W^{2}]=e^{-0.82}=0.44043$.

\textbf{Method 2 (Asmussen--Kroese estimator).} Conditionally on the
environment $\cE$, the terms $Z_i=X_i\Pi_i$ are independent with tails $\bar F_i(z)=\min\{1,(\Pi_i/z)^{\alpha_X}\}$, which allows one to apply the identity \cite{AK2006}
\begin{align}
\label{eq:AK}
\bbp\bigl(S>u\mid\cE\bigr)
&=\sum_{i}\bbe\Bigl[\bar F_i\bigl(\max\{M^{(i)},\,u-S^{(i)}\}\bigr)
\Bigm|\cE\Bigr],\\
M^{(i)}&=\max_{j\ne i}Z_j,\qquad S^{(i)}=\sum_{j\ne i}Z_j .\notag
\end{align}
giving an unbiased estimator of Asmussen--Kroese type; its empirical standard errors are reported in Table~\ref{tab:insurance}. Replacing $u\mapsto u+\hat C(\infty)$ (an $\cE$-measurable quantity) gives an estimate of the lower bound $\bbp(\mathbf D(\infty)-\hat C(\infty)>u)$. Since
\begin{equation}
\label{eq:sandwich}
\bbp\bigl(\mathbf D(\infty)-\hat C(\infty)>u\bigr)
\le\psi(u)\le\bbp\bigl(\mathbf D(\infty)>u\bigr)
\end{equation}
(the left inequality follows from \eqref{eq:discrete} as $k\to\infty$, and the right one from Theorem~\ref{thm:main}(i)). Together, the two estimates give a rigorous two-sided numerical localization of $\psi(u)$.

\textbf{Method 3 (control via Dufresne's identity).} For
$\xi(t)=\mu t+\sigma B(t)$,
\begin{equation}
\label{eq:dufresne}
\hat C(\infty)=\int_0^{\infty}e^{-\xi(s)}\diff s
\overset{d}{=}\frac{2}{\sigma^{2}\,\Gamma_{a}},
\qquad\Gamma_a\sim\mathrm{Gamma}(a,1),\quad a=\frac{2\mu}{\sigma^{2}}=11.11,
\end{equation}
\cite{Dufresne1990}; in particular
$\bbe[\hat C(\infty)]=(\mu-\sigma^{2}/2)^{-1}=2.19780$ and $\bbe[\hat C(\infty)^{p}]<\infty$ \emph{if and only if} $p<a=11.11$ --- so the condition $p_2=3.1$ of Lemma~\ref{lem:premium} holds with a wide margin. Simulation of the premiums by the Brownian bridge scheme ($2\cdot10^{5}$ trajectories) gives $\bbe[\hat C(\infty)]=2.1972\pm0.0016$ and quantiles $(50\%,90\%,99\%)=(2.060,3.126,4.593)$ against the exact $(2.062,3.125,4.588)$.

\begin{table}[ht]
\centering
\caption{Verification of Theorem~\ref{thm:main}. $\Sigma(u)$: exact value
by \eqref{eq:closed_form}; $\bbp(\mathbf D(\infty)>u)$ and the lower
bound \eqref{eq:sandwich}: Asmussen--Kroese estimator, $2\cdot10^{5}$
replications.}
\label{tab:insurance}
\scriptsize
\setlength{\tabcolsep}{3pt}
\begin{tabular}{@{}rccccc@{}}
\toprule
$u$ & $\Sigma(u)$ (exact) & $\bbp(\mathbf D(\infty)>u)\pm$s.e. &
lower bound & $\dfrac{\bbp(\mathbf D>u)}{\Sigma(u)}$ &
$\dfrac{\psi(u)}{\bbp(\mathbf D>u)}\in$ \\
\midrule
$10^{2}$ & $7.8709\cdot10^{-5}$  & $8.4259\cdot10^{-5}\pm1.6\cdot10^{-7}$
& $7.9645\cdot10^{-5}$  & $1.0705$ & $[0.9452,\,1]$ \\
$10^{3}$ & $7.8709\cdot10^{-7}$  & $7.9223\cdot10^{-7}\pm1.4\cdot10^{-9}$
& $7.8792\cdot10^{-7}$  & $1.0065$ & $[0.9946,\,1]$ \\
$10^{4}$ & $7.8709\cdot10^{-9}$  & $7.8759\cdot10^{-9}\pm1.4\cdot10^{-11}$
& $7.8716\cdot10^{-9}$ & $1.0006$ & $[0.9995,\,1]$ \\
$10^{5}$ & $7.8709\cdot10^{-11}$ & $7.8713\cdot10^{-11}\pm1.4\cdot10^{-13}$
& $7.8709\cdot10^{-11}$ & $1.0000$ & $[0.99995,\,1]$ \\
\bottomrule
\end{tabular}
\end{table}

Table~\ref{tab:insurance} illustrates Theorem~\ref{thm:main} and Corollary~\ref{cor:RV}: the ratio $\bbp(\mathbf D(\infty)>u)/\Sigma(u)$ tends to one, and the sandwich
\eqref{eq:sandwich} narrows. The formal first-order term for its lower
endpoint is $2\bbe[\Theta\hat C(\infty)]/(\bbe[\Theta]\,u)$, with $\Theta:=\sum_i\Pi_i^{\alpha_X}$ and $\alpha_X=2$; this is the heuristic of Section~\ref{sec:second_order}, not a second-order assertion about $\psi$. The ratio $\psi(u)/\bbp(\mathbf D(\infty)>u)$ cannot exceed $1$ by Theorem~\ref{thm:main}(i), a useful correctness test for the numerics.

\textbf{Validation of the estimator.} The estimator \eqref{eq:AK} was
checked against direct simulation (same environment, $2\cdot10^{7}$ replications): the ratio AK/direct MC equals $1.0000$ at $u=2$, $1.0004$ at $u=5$, $0.9971$ at $u=10$, $0.9892$ at $u=30$; the last two ratios are approximately $1.8$ and $1.6$ standard errors below one, respectively. At $u=100$ a pool of $1.44\cdot10^{8}$ direct replications gives $8.351\cdot10^{-5}\pm0.076\cdot10^{-5}$ against $8.4259\cdot10^{-5}$ by
\eqref{eq:AK} (a discrepancy of $0.99$ standard errors). At $u=10^{5}$
the relative error of \eqref{eq:AK} is $0.18\%$ with $2\cdot10^{5}$ replications, whereas the direct method would need about $4\cdot10^{15}$ replications for the same accuracy.

\textbf{Regime diagnostics.} The root of $\bbe[W^{\kappa}]=1$ is
$\kappa=2\mu/\sigma^{2}=11.11\gg J_F^{+}=2$: the investment risk is much lighter than the insurance risk; the regime is insurance dominance.

\subsection{Financial dominance}
\label{subsec:num_financial}

\textbf{Model.} $W_i$ Pareto with $x_m=0.5$, $\beta=3$;
$X_i\sim\mathrm{Exp}(1)$. Then $\bbe[W]=0.75<1$, $\bbe[\log W]=\log0.5+1/3=-0.3598<0$, $\bbe[X^{4}]=24<\infty$: Assumption~\ref{ass:B} holds.

\textbf{The Cram\'er root.}
$\bbe[W^{s}]=3\cdot0.5^{s}/(3-s)$; solving $\bbe[W^{\kappa}]=1$ by Brent's method (Newton's method is unstable near the vertical asymptote $s\uparrow\beta$) gives
\begin{equation*}
\boxed{\ \kappa=2.45156\ }<\ \beta=3 .
\end{equation*}
The contraction condition $\bbe[W^{\alpha}]<1$ holds for all $\alpha\in(0,2.4516)$: $\bbe[W^{0.5}]=0.849$, $\bbe[W]=0.750$, $\bbe[W^{1.5}]=0.707$, $\bbe[W^{2}]=0.750$, and $\bbe[W^{2.4}]=0.947$.

The conditions of Theorem~\ref{thm:goldie} are verified numerically: $\bbe[W^{\kappa}\log W]=1.1302\in(0,\infty)$ and $\bbe[X^{\kappa}]=\Gamma(1+\kappa)=3.152<\infty$.

\textbf{Exact verification of Corollary~\ref{cor:no_polylog}.} By
Proposition~\ref{prop:product} the quantity $\bbp(\Pi_n>x)$ is computed exactly. Table~\ref{tab:financial} gives $\max_n\bbp(\Pi_n>x)$. Since $\{X_n>1\}\cap\{\Pi_n>x\}\subseteq\{X_n\Pi_n>x\}$ and $X_n$ is independent of $\Pi_n$, the rigorous bound $\bbp(\mathbf D(\infty)>x)\ge\bbp(X>1)\max_n\bbp(\Pi_n>x)$ holds, with $\bbp(X>1)=e^{-1}$ in this example. The comparison is with $x^{-\beta}(\ln x)^{2}$.

\begin{table}[ht]
\centering
\caption{Exact values of $\max_{n}\bbp(\Pi_n>x)$
(Proposition~\ref{prop:product}) against the hypothetical estimate
$x^{-\beta}(\ln x)^{2}$. The asymptotic slope is
$1/\Lambda'(\kappa)=0.8848$ with
$\Lambda'(\kappa)=\bbe[W^{\kappa}\log W]=1.1302$; the tabulated values of
$n^{*}/\ln x$ ($0.90$, $0.90$, $0.90$, $0.89$) reflect the finite-size
correction and converge to $0.885$ (at $\ln x=1000$ one has $n^{*}=885$).
The factor $\bbp(X>1)=e^{-1}$ from the lower bound does not change the
conclusion: the exceedance remains above one already at $\ln x=20$.}
\label{tab:financial}
\begin{tabular}{@{}rrrrrr@{}}
\toprule
$\ln x$ & $n^{*}$ & $\ln\max_{n}\bbp(\Pi_n>x)$ &
$\ln\bigl[x^{-3}(\ln x)^{2}\bigr]$ & exceedance & $\ln x^{-\kappa}$ \\
\midrule
$20$  & $18$ & $-52.90$  & $-54.01$  & $3.0\cdot10^{0}$  & $-49.03$ \\
$40$  & $36$ & $-102.27$ & $-112.62$ & $3.1\cdot10^{4}$  & $-98.06$ \\
$60$  & $54$ & $-151.50$ & $-171.81$ & $6.6\cdot10^{8}$  & $-147.09$ \\
$100$ & $89$ & $-249.82$ & $-290.79$ & $6.2\cdot10^{17}$ & $-245.16$ \\
\bottomrule
\end{tabular}
\end{table}

\textbf{Direct simulation.} Simulation of $10^{7}$ replications of the
perpetuity $\mathbf D(\infty)$ with seed $2024$ and truncation at $\Pi_n<10^{-14}$ used at most $156$ terms and gives Hill estimates $2.3077$, $2.4111$, and $2.3913$ at $k=10^{3},10^{4},10^{5}$ upper order statistics. For the deterministic threshold-quantile benchmark, define $t$ by $\bar F_D(t)=k/n$ and compute
\begin{equation}
\label{eq:hill_benchmark}
\alpha_H(t):=\frac1{\bbe[\ln(D/t)\mid D>t]}
=\frac{\bar F_D(t)}{\int_t^\infty\bar F_D(y)\,y^{-1}\diff y}.
\end{equation}
This is the limiting Hill estimate at the threshold-quantile, not the mean of the finite-sample estimator. Fixed-point quadrature at $n=10^{7}$ gives $2.4448$, $2.4337$, and $2.4020$ for the three values of $k$, respectively. The benchmark therefore accounts for the second-order bias visible at these thresholds, while the estimates remain far from $\beta=3$.

For the exact tail calculation, the recurrence $D_{n+1}\overset d=W(X+D_n)$ is iterated on logarithmic grids with cubic interpolation and $h=\ln2/m$, $m=80,160,320$. Grid refinement and fourth-order Richardson extrapolation give the Goldie constant $C_\infty=7.82788$.

\subsection{A methodological warning}
\label{subsec:warning}

The local slope of $x^{-\beta}(\ln x)^{2}$ in log-log coordinates is $-\beta+2/\ln x$, which at $x\approx50$ gives $-2.49$, practically coinciding with $-\kappa=-2.45$. Accordingly, on the range accessible to direct simulation both models describe the data almost equally. The table uses exact fixed-point quadrature rather than the noisy direct estimates:

\begin{center}
\begin{tabular}{@{}rccc@{}}
\toprule
$x$ & $\bbp(\mathbf D(\infty)>x)$ (exact) & $\bbp\cdot x^{\kappa}$ &
$\bbp\cdot x^{3}/(\ln x)^{2}$ \\
\midrule
$20$  & $4.8188\cdot10^{-3}$ & $7.456$ & $4.296$ \\
$50$  & $5.2518\cdot10^{-4}$ & $7.681$ & $4.290$ \\
$100$ & $9.693\cdot10^{-5}$ & $7.755$ & $4.571$ \\
$300$ & $6.599\cdot10^{-6}$ & $7.804$ & $5.477$ \\
\bottomrule
\end{tabular}
\end{center}

On the exact values the two descriptions begin to separate visibly around $x\approx100$, and the distinction is clear at $x=300$. Direct simulation can conceal this separation because sampling noise is substantial at these levels. The comparison therefore uses exact fixed-point quadrature together with the root $\kappa$. This explains why the hypothesis of a logarithmic correction at the index $\beta$ looks plausible at moderate levels, and serves as a warning against testing it by simulation alone. To reach levels $x^{-\kappa}\lesssim10^{-10}$ one should use Cram\'er's change of measure (with tilting $\diff\widetilde{\bbp}/\diff\bbp=W^{\kappa}$, under which $\bbe_{\widetilde{\bbp}}[\log W]=\Lambda'(\kappa)>0$) and regenerative schemes \cite{CDV2014}.

\section{A remark on the second order}
\label{sec:second_order}

The main theorem (Theorem~\ref{thm:main}) gives only the leading term. A natural next question is the rate of convergence of $\psi(u)/\Sigma(u)$ to $1$ and the form of the correction. A complete answer requires a direct second-order analysis of the supremum $\sup_{k\ge1}[\sum_{i\le k}X_i\Pi_i-\hat C(\tau_k)]$, not just the sandwich \eqref{eq:sandwich}: the sandwich has itself a relative width of the order relevant for the correction and therefore cannot identify its coefficient.

For the \emph{lower endpoint} of the sandwich, conditional on the environment, the single-big-jump approximation for Pareto claims gives
\begin{equation*}
\bbp(\mathbf D(\infty)-\hat C(\infty)>u\mid\cE)
\approx\Theta\,(u+\hat C(\infty))^{-\alpha_X},
\qquad \Theta=\sum_i\Pi_i^{\alpha_X}.
\end{equation*}
Under a second-order smoothness condition on the claim tail and a tail condition such as $\bbp(\hat C(\infty)>x)=O(x^{-p})$ with $p>\alpha_X+1$, together with the integrability needed for the expansion, this suggests
\begin{equation}
\label{eq:second_order_lower}
\bbp(\mathbf D(\infty)-\hat C(\infty)>u)
=\bbp(\mathbf D(\infty)>u)
\left(1-\frac{\alpha_X\bbe[\Theta\hat C(\infty)]}
{\bbe[\Theta]\,u}+o(u^{-1})\right).
\end{equation}
The weighting by $\Theta$ reflects the dependence between $\Theta$ and $\hat C$ through the same environment; in general $\bbe[\Theta\hat C(\infty)]\ne\bbe[\Theta]\,\bbe[\hat C(\infty)]$. Regular variation of the unshifted tail alone is insufficient for \eqref{eq:second_order_lower}: for a fixed deterministic shift it yields only long-tailedness, not a second-order expansion.

The aggregate-claim term $\bbp(\mathbf D(\infty)>u)-\Sigma(u)$ must be considered separately. In the independent Pareto example with $\alpha_X>1$ it is positive at absolute order $u^{-\alpha_X-1}$, so its relative order is $1/u$ and it may compete with the negative premium correction. For $\alpha_X<1$ the subexponential convolution correction has relative order $u^{-\alpha_X}$, while at $\alpha_X=1$ a logarithmic factor appears; thus no universal $1/u$ rate is available. The sign of the total correction is not determined in general.

A precise second-order theorem for $\psi$ itself remains open. In particular, \eqref{eq:second_order_lower} concerns only the lower bound in \eqref{eq:sandwich}: for $\psi$ one must analyse the premiums $\hat C(\tau_k)$ accumulated up to the ruin-causing claim time, together with the preceding claims. This temporal structure is not captured by a shift of $\mathbf D(\infty)$ by $\hat C(\infty)$.

\section{Discussion}
\label{sec:discussion}

\begin{table}[ht]
\centering
\caption{Two dominance regimes.}
\label{tab:comparison}
\small
\setlength{\tabcolsep}{4pt}
\begin{tabular}{@{}>{\raggedright\arraybackslash}p{0.24\textwidth}>{\raggedright\arraybackslash}p{0.35\textwidth}>{\raggedright\arraybackslash}p{0.35\textwidth}@{}}
\toprule
 & Insurance dominance & Financial dominance \\
\midrule
Claim tail $X$ & heavy, $F\in\cD\cap\cA$ & light,
$\bbe[X^{\beta+\eps}]<\infty$ \\[0.3em]
Factor tail $W$ & light under the averaged separate-moment contraction
\eqref{eq:contraction} & heavy,
$\bbp(W>x)=(x_m/x)^\beta$ \\[0.3em]
Root $\bbe[W^\kappa]=1$ & $\kappa>J_F^+$ in the scalar example &
$\kappa<\beta$ in the scalar example \\[0.3em]
TAI for $\{X_i\Pi_i\}$ & proved in Lemma~\ref{lem:H1} & fails for a common
heavy factor \\[0.3em]
Tail of $\mathbf D(\infty)$ & full equivalence
(Thm.~\ref{thm:main}) &
$\sim C_\infty x^{-\kappa}$ (Thm.~\ref{thm:goldie}) \\[0.3em]
Log-corrections & absent from the leading insurance term & finite products;
subcritical/critical forms in Section~\ref{sec:critical} \\[0.3em]
Effect of premiums & leading term unchanged
(Thm.~\ref{thm:main}) & two-sided bounds \cite{EKS,KLP2026}; exact
asymptotics \cite{Promyslov2026} in the homogeneous L\'evy--renewal
setting; non-homogeneous case open \\
\bottomrule
\end{tabular}
\end{table}

The comparison shows why the tail index of a single factor does not by itself determine the perpetuity tail. In the pure-power financial example, the Cram\'er root of the multiplicative random walk is decisive. In the insurance example, the claim tail is heavier and the discounted aggregate is driven by a single big claim.

\textbf{Open problems.}
\begin{enumerate}[label=\textup{(\arabic*)},leftmargin=2.2em]
\item Obtain analogues of Theorems~\ref{thm:goldie},
\ref{thm:subcritical}, and~\ref{thm:critical} for non-homogeneous factors.
A candidate exponent would require a suitable limiting cumulant equation, but neither its existence nor exact asymptotics follows in general.
\item Determine the effect of premiums in the non-homogeneous financial
regime. In the homogeneous L\'evy--renewal setting, the decay rate is determined by the price process, and premiums enter only through the constant (two-sided bounds \cite{EKS,KLP2026}, exact asymptotics
\cite{Promyslov2026}); the non-homogeneous extension remains open.
\item Prove the second-order asymptotics of $\psi$ itself, including the
temporal structure of $\hat C(\tau_k)$. Section~\ref{sec:second_order} explains why the sandwich alone is insufficient.
\item Obtain finite-horizon, locally uniform in time versions of
Theorem~\ref{thm:main}.
\end{enumerate}


\end{document}